\documentclass[11pt,reqno]{amsart}

\usepackage{amsmath,amssymb,amsthm,amsfonts,mathtools}
\usepackage{microtype}
\usepackage{xcolor}
\usepackage{cite}
\usepackage[textwidth=16cm,textheight=21cm,centering]{geometry}
\usepackage{hyperref}

\hypersetup{
  hidelinks,
  pdftitle={Nonlinear exponential twists of Mobius convolutions},
  pdfauthor={Shijun Sun},
  pdfsubject={Analytic number theory},
  pdfkeywords={Mobius convolutions, nonlinear exponential twists,
    fractional-power phases, exponent pairs, Vaughan identity}
}

\allowdisplaybreaks
\numberwithin{equation}{section}

\theoremstyle{plain}
\newtheorem{lemma}{Lemma}[section]
\newtheorem{theorem}[lemma]{Theorem}
\newtheorem{corollary}[lemma]{Corollary}

\theoremstyle{definition}

\renewcommand{\Re}{\operatorname{Re}}

\newcommand{\id}{\mathrm{id}}
\newcommand{\sgn}{\operatorname{sgn}}

\title[Nonlinear exponential twists]
  {Nonlinear exponential twists of Möbius convolutions}
\author{Shijun Sun}
	\address{School of Mathematics and Statistics, Shandong University, Weihai\\Weihai, Shandong 264209, China}
    \email{sunshijun@mail.sdu.edu.cn}
\date{}

\begin{document}

\begin{abstract}
Let $\mu_k$ be the $k$-fold Dirichlet convolution of the M\"obius
function.
For fixed $k\geq1$ and $0<\theta<1$, we estimate
\[
 S_{k,\theta}(X,\alpha)=\sum_{n\leq X}\mu_k(n)e(\alpha n^\theta),
\]
where, as usual, $e(t):=\exp(2\pi i t)$.
Writing $T=|\alpha|X^\theta$, we prove uniformly for real $\alpha\ne0$
that, for $X\geq2$ and every $\varepsilon>0$,
\[
 S_{k,\theta}(X,\alpha)\ll_{k,\theta,\varepsilon} X^\varepsilon
 \left(X^{5/6}+XT^{-1/2}
       +\min\{(XT)^{1/2},X^{3/4}T^{1/6}\}\right).
\]
The main inputs are a Vaughan identity due to Cao and Zhai
\cite{CaoZhaiConditionalResults}
and classical bilinear exponent-pair estimates.
\end{abstract}

\maketitle

\section{Introduction}\label{sec:introduction}

Let $\mu$ denote the M\"obius function, and write $*$ for Dirichlet
convolution.  For a fixed integer $k\geq1$, set
\[
  \mu_k=\underbrace{\mu*\cdots*\mu}_{k\text{ factors}}.
\]
Its Dirichlet series is
\[
  \sum_{n\geq1}\frac{\mu_k(n)}{n^s}=\zeta(s)^{-k}
  \quad (\Re s>1).
\]
We study the exponential sum
\begin{equation}\label{eq:intro-S}
  S_{k,\theta}(X,\alpha)
  :=\sum_{n\leq X}\mu_k(n)e(\alpha n^\theta),
  \qquad e(t):=\exp(2\pi i t),
\end{equation}
where $0<\theta<1$ and $\alpha\in\mathbb R\setminus\{0\}$.
We ask whether, for fixed $\alpha$, one can obtain a bound
\[
  S_{k,\theta}(X,\alpha)\ll_{k,\alpha,\theta} X^{1-\delta}
  \qquad\text{with }\delta=\delta(\theta)>0
\]
for every fixed $k$.  We also ask how the bound changes when $\alpha$
varies with $X$.  On $X<n\leq2X$ the phase changes by
$|\alpha|((2X)^\theta-X^\theta)=(2^\theta-1)T$, where $T=|\alpha|X^\theta$.

For linear twists of the same coefficients, Basak, Robles, and
Zaharescu \cite[Theorem~1.2]{BasakRoblesZaharescuMobiusConvolutions}
give a rational-approximation estimate for fixed $k\geq2$.
Dong, Robles, Zaharescu, and Zeindler
\cite[version~1, Theorem~4.1]{DongRoblesZaharescuZeindlerExponentialSums}
treat convolution powers of bounded functions satisfying the
linear exponential sum estimate in their equation~(4.4), including
the case $f=\mu$.  The frequency in these estimates is constant
throughout the sum.  Replacing it by $\alpha n^{\theta-1}$ would
make it depend on $n$.

Robles \cite[Theorems~1.1 and~1.3]{RoblesFractionalZetaPowers}
studies the coefficients $d_z$ of $\zeta(s)^z$ with the same linear
phase, for $z=\pm a/b$, $0<a<b$, and for the endpoint $z=-1$.
His discussion following Theorem~1.3 proposes extending the argument
beyond $|z|\leq1$ by allowing divisor-bounded short coefficients.
For fixed $k$, such coefficient bounds cost only $X^\varepsilon$
in the present problem.  The issue here is therefore to combine the
convolution decomposition with nonlinear exponential-sum estimates
without degrading the power of $X$ as $k$ increases.

For $k=1$, Gu and Wei
\cite[Proposition~1.5]{GuWeiMobiusDisjointness} give qualitative
cancellation applicable to every $0<\theta<1$, since
$\alpha((n+1)^\theta-n^\theta)\to0$.  At $\theta=1/2$,
Sankaranarayanan \cite[Theorem~2]{SankaranarayananNonlinearTwists}
states a dyadic bound with leading scale $X^{3/4}$ and additional
logarithmic and frequency factors.  For fixed nonzero $\alpha$,
that published bound is stronger than the $X^{5/6+\varepsilon}$
estimate obtained here for $k=1$.

Baier \cite[Theorem~1]{BaierNonlinearExponentialSums} estimates
nonlinear twists of Dirichlet-series coefficients under analytic
continuation assumptions and the generalized Lindel\"of hypothesis
for character twists in the $t$- and $q$-aspects.  His continuation
assumption requires $(s-1)^mF(s)$ to be entire for some $m$.
This fails for $F(s)=\zeta(s)^{-k}$ because of the poles at zeros of
$\zeta$.  Results involving M\"obius factors and additional
automorphic coefficients, such as
\cite{AcharyaSinghHeckeExponentialSum,ZhangHeckeExponentialFunctions},
concern different coefficient sequences and do not provide the pure
convolution estimate considered here.

Throughout, $k\geq1$ and $0<\theta<1$ are fixed.  The exponents in our
bounds are independent of $k$, although the implied constants may depend
on $k$ and $\theta$.

We first give an explicit answer for fixed frequency.

\begin{theorem}\label{thm:fixed}
Let $\alpha\ne0$ be fixed.  For $X\geq2$ and every $\varepsilon>0$,
\[
 S_{k,\theta}(X,\alpha)
 \ll_{k,\theta,\alpha,\varepsilon} X^{\sigma(\theta)+\varepsilon},
\]
where
\begin{equation}\label{eq:piecewise}
 \sigma(\theta)=
 \begin{cases}
  1-\theta/2,&0<\theta\leq1/3,\\
  5/6,&1/3<\theta\leq2/3,\\
  (1+\theta)/2,&2/3<\theta\leq3/4,\\
  3/4+\theta/6,&3/4<\theta<1.
 \end{cases}
\end{equation}
\end{theorem}

In particular, $\delta=(1-\sigma(\theta))/2>0$ answers the first
question in the introduction.  The last line of \eqref{eq:piecewise}
gives $\sigma(9/10)=9/10$, and $\sigma(\theta)\to11/12$ as
$\theta\to1^-$.  The constants may depend on $\theta$.

The next result explains the change at $\theta=3/4$.
It gives two estimates for the term that grows with $T$.

\begin{theorem} \label{thm:uniform}
Let $X\geq2$, $\alpha\ne0$ and $T=|\alpha|X^\theta$.
For every $\varepsilon>0$,
\begin{equation}\label{eq:uniform}
 |S_{k,\theta}(X,\alpha)|
 \ll_{k,\theta,\varepsilon} X^\varepsilon
 \min\left\{X,\ X^{5/6}+XT^{-1/2}
      +\min\{(XT)^{1/2},X^{3/4}T^{1/6}\}\right\}.
\end{equation}
\end{theorem}

Indeed,
\[
 \frac{X^{3/4}T^{1/6}}{(XT)^{1/2}}
   =\left(\frac{X^{3/4}}{T}\right)^{1/3}.
\]
The second estimate is stronger for $T>X^{3/4}$.  At $T=X$ it gives
$X^{11/12+\varepsilon}$, and it still gives a power saving at
$T=X^{3/2-\delta}$ for any fixed $0<\delta<3/2$.

Higher frequencies can be treated by varying the exponent pair.
We use exponent pairs $(\kappa,\lambda)$ in the sense of
\cite[Section~3.3, pp.~29--31]{GrahamKolesnikVanDerCorput}.
In particular $0\leq\kappa\leq1/2\leq\lambda\leq1$.  Write
\begin{equation}\label{eq:A}
 (u,v)=A(\kappa,\lambda)
 =\left(\frac{\kappa}{2(1+\kappa)},
        \frac{1+\kappa+\lambda}{2(1+\kappa)}\right),
 \qquad d=1+u-v.
\end{equation}
The classical $A$-process gives the exponent pair $(u,v)$
\cite[Theorem~3.8, p.~33]{GrahamKolesnikVanDerCorput}.
The same two numbers will occur when we choose the length of the
short intervals in the bilinear sum.

\begin{theorem} \label{thm:pair}
For any fixed exponent pair $(\kappa,\lambda)$, use \eqref{eq:A} and put
\begin{equation}\label{eq:W}
 W(X,T)=X^{5/6}+XT^{-1/2}
     +\min\{(XT)^{1/2},X^{1-d/2}T^u\}.
\end{equation}
For $X\geq2$, $\alpha\ne0$, $T=|\alpha|X^\theta$ and $\varepsilon>0$,
\begin{equation}\label{eq:general}
 |S_{k,\theta}(X,\alpha)|
 \ll_{k,\theta,\kappa,\lambda,\varepsilon}
 X^\varepsilon\min\{X,W(X,T)\}.
\end{equation}
\end{theorem}

The choice $(\kappa,\lambda)=(1/2,1/2)$ gives $(u,v)=(1/6,2/3)$
and $d=1/2$, hence Theorem~\ref{thm:uniform}.  Repeated applications
of \eqref{eq:A} extend the frequency range.

\begin{corollary} \label{cor:poly}
Fix $0<\delta<L$.  There exists $\eta=\eta(\delta,L)>0$ such that
\[
 S_{k,\theta}(X,\alpha)\ll_{k,\theta,\delta,L}X^{1-\eta}
 \qquad (X^\delta\leq|\alpha|X^\theta\leq X^L,\ X\geq2).
\]
\end{corollary}

On each dyadic interval we use the Vaughan identity of Cao and
Zhai \cite[Lemma~4.1]{CaoZhaiConditionalResults}.  The bilinear inputs
are classical: the first follows from Iwaniec and Kowalski
\cite[Corollary~7.4]{IwaniecKowalskiAnalyticNumberTheory}, while the
exponent-pair branch specializes the monomial estimates of Liu and Wu
\cite[Lemma~3.1]{LiuWuLargePrimeFactor}; see also Cao and Zhai
\cite[Lemma~4.5]{CaoZhaiConditionalResults}.  A related estimate with a
product restriction occurs in the monomial case of the proof of Guo,
Guo and Jing \cite[Theorem~1.1, Section~4]{GuoGuoJingPolynomialExponentialSums}.
We give proofs adapted to the present cutoffs and frequency parameter,
and apply these inputs by grouping the factors of $\tau_k$ into either
a long unweighted variable or a balanced bilinear sum.  This yields
uniform bounds for the fractional-power twists of $\mu_k$, with
exponents independent of the fixed convolution order $k$.

\section{The Vaughan decomposition}
\label{sec:vaughan-decomposition}

To estimate \eqref{eq:intro-S}, we first study the difference
$S_{k,\theta}(2X,\alpha)-S_{k,\theta}(X,\alpha)$.  The key to splitting
this difference is the convolution inverse of $\mu_k$.

Let $\mathbf{1}$ be the constant function $\mathbf{1}(n)=1$ and
$\id$ the Dirichlet convolution identity, given by
$\id(1)=1$ and $\id(n)=0$ for $n>1$.  Set
\[
  \tau_k:=\underbrace{\mathbf{1}*\cdots*\mathbf{1}}_{k\text{ factors}}.
\]
Since $\mu*\mathbf{1}=\id$ and $|\mu|\leq\mathbf{1}$, we have
\[
  \mu_k*\tau_k=\id,\qquad |\mu_k(n)|\leq\tau_k(n).
\]
Write the dyadic difference as
\[
  N_{k,\theta}(X,\alpha)
  :=\sum_{X<n\leq2X}\mu_k(n)e(\alpha n^\theta).
\]
The notation $m\sim M$ means $M<m\leq2M$.  When decomposing positive
integers into dyadic blocks, we isolate $\{1\}$ and assign it scale $1$.

For the classical Vaughan identity see
\cite[Section~17.1, pp.~55--56]{MontgomeryVaughanPrimesSieves}.
A related splitting of a convolution for $\Lambda$ occurs in
\cite[Appendix~C, equation~(C.22), p.~125]{IwaniecLuoSarnakLowZeros}.
For $\mu_k$ we use the following identity of Cao and Zhai
\cite[Lemma~4.1, pp.~13--14]{CaoZhaiConditionalResults}.

For $U,V\geq1$, define the truncated functions
\[
  \mu_{k,U}(n):=\mu_k(n)\mathbf{1}_{n\leq U},
  \qquad
  \mu_{k,V}(n):=\mu_k(n)\mathbf{1}_{n\leq V}.
\]

\begin{lemma}[Vaughan identity for $\mu_k$, after Cao--Zhai]
\label{lem:vaughan-muk}
For all $U,V\geq1$,
\begin{equation}
  \mu_k
  =\mu_{k,U}+\mu_{k,V}-\mu_{k,U}*\tau_k*\mu_{k,V}
   +(\mu_k-\mu_{k,U})*\tau_k*(\mu_k-\mu_{k,V}).
  \label{eq:vaughan-identity}
\end{equation}
Suppose $1\leq U,V<X$, and put
\[
  A:=\tau_k*\mu_{k,U},\qquad B:=\mu_{k,U}*\mu_{k,V}.
\]
Then
\begin{equation}
  N_{k,\theta}(X,\alpha)=-\Sigma_1-\Sigma_2-\Sigma_3,
  \label{eq:three-vaughan-pieces}
\end{equation}
where
\begin{align}
  \Sigma_1
  &:={}
  \sum_{\substack{X<mn\leq2X\\m>U,\ n>V}}
       A(m)\mu_k(n)e\bigl(\alpha m^\theta n^\theta\bigr),
  \label{eq:sigma-one}\\
  \Sigma_2
  &:={}
  \sum_{U<m\leq UV}B(m)
       \sum_{X/m<n\leq2X/m}
       \tau_k(n)e\bigl(\alpha m^\theta n^\theta\bigr),
  \label{eq:sigma-two}\\
  \Sigma_3
  &:={}
  \sum_{m\leq U}B(m)
       \sum_{X/m<n\leq2X/m}
       \tau_k(n)e\bigl(\alpha m^\theta n^\theta\bigr).
  \label{eq:sigma-three}
\end{align}
Moreover,
\begin{equation}
  |A(m)|,\ |B(m)|\leq\tau_{2k}(m),
  \qquad
  |\mu_k(n)|\leq\tau_k(n).
  \label{eq:vaughan-coefficients}
\end{equation}
\end{lemma}

\begin{proof}
The Dirichlet series of $\tau_k$ is $\zeta(s)^k$.  The series of $\mu_k$ is
$\zeta(s)^{-k}$.  Both converge absolutely for $\Re s>1$.
The Dirichlet polynomials of $\mu_{k,U}$ and $\mu_{k,V}$ are
\[
  F_U(s):=\sum_{n\leq U}\frac{\mu_k(n)}{n^s},
  \qquad
  F_V(s):=\sum_{n\leq V}\frac{\mu_k(n)}{n^s}.
\]
For $\Re s>1$, expanding the product gives
\begin{align*}
  &\zeta(s)^k\bigl(\zeta(s)^{-k}-F_U(s)\bigr)
             \bigl(\zeta(s)^{-k}-F_V(s)\bigr)\\
  &\qquad=\zeta(s)^{-k}-F_U(s)-F_V(s)+\zeta(s)^k F_U(s)F_V(s).
\end{align*}
Rearranging,
\begin{align*}
  \zeta(s)^{-k}
  &= F_U(s)+F_V(s)-\zeta(s)^k F_U(s)F_V(s)\\
  &\quad+\zeta(s)^k\bigl(\zeta(s)^{-k}-F_U(s)\bigr)
                   \bigl(\zeta(s)^{-k}-F_V(s)\bigr).
\end{align*}
Comparing Dirichlet coefficients gives \eqref{eq:vaughan-identity}.

Now let $1\leq U,V<X$.  By the support of $\mu_k-\mu_{k,U}$,
\[
  \bigl(\tau_k*(\mu_k-\mu_{k,U})\bigr)(m)
  =(\id-A)(m)
  =\begin{cases}
     0, & m\leq U,\\
     -A(m), & m>U.
   \end{cases}
\]
Thus, for $r>X$, \eqref{eq:vaughan-identity} gives
\begin{align*}
  \mu_k(r)
  &=-(B*\tau_k)(r)
     +\bigl((\id-A)*(\mu_k-\mu_{k,V})\bigr)(r)\\
  &=-\sum_{\substack{mn=r\\m\leq UV}}B(m)\tau_k(n)
     -\sum_{\substack{mn=r\\m>U,\ n>V}}A(m)\mu_k(n),
\end{align*}
where $B(m)=0$ for $m>UV$.  Summing with the phase gives
\begin{align*}
  N_{k,\theta}(X,\alpha)
  &=-\Sigma_1
    -\sum_{\substack{X<mn\leq2X\\U<m\leq UV}}
       B(m)\tau_k(n)e\bigl(\alpha(mn)^\theta\bigr)\\
  &\quad
    -\sum_{\substack{X<mn\leq2X\\m\leq U}}
       B(m)\tau_k(n)e\bigl(\alpha(mn)^\theta\bigr)\\
  &=-\Sigma_1-\Sigma_2-\Sigma_3.
\end{align*}
Finally, $|\mu_{k,U}|,|\mu_{k,V}|\leq|\mu_k|\leq\tau_k$ gives
\[
  |A|\leq\tau_k*|\mu_{k,U}|\leq\tau_{2k},
  \qquad
  |B|\leq|\mu_{k,U}|*|\mu_{k,V}|\leq\tau_{2k}.
\]
\end{proof}

We shall take $U=V=X^{1/3}$.  In $\Sigma_1$ both factors exceed
$X^{1/3}$.  In $\Sigma_2$ the same conclusion follows from
\[
  X^{1/3}<m\leq X^{2/3},\qquad n>X/m\geq X^{1/3}.
\]
We call these two sums Type II.  In the Type-I sum $\Sigma_3$, the
factor $m$ may be as small as $1$.  We will expand $\tau_k(n)$ to
find a variable or a group of variables over which to sum.

\section{Exponent-pair input on arbitrary subintervals}
\label{sec:exponent-pair-input}

For fixed $n$, the product condition restricts $m$ to
\[
  (M,2M]\cap(X/n,2X/n].
\]
This interval can be much shorter than $M$.  We need estimates valid
on every such interval, both for the original phase and for the
difference of two phases arising from Cauchy--Schwarz.

The next lemma is the pure-power specialization of the standard
exponent-pair estimate in Graham and Kolesnik
\cite[Section~3.3, (3.3.3)--(3.3.4), p.~31]{GrahamKolesnikVanDerCorput}.

\begin{lemma}\label{lem:pure-power-exponent-pair}
Let $M\geq1$, $I\subseteq[M,2M]$ be an interval, and $\gamma\ne0$ be real.
For every exponent pair $(\kappa,\lambda)$ and $0<\theta<1$, put
$Y=|\gamma|M^{\theta-1}$.  Then
\begin{equation}\label{eq:pure}
 \left|\sum_{m\in I\cap\mathbb Z}e(\gamma m^\theta)\right|
 \ll_{\theta,\kappa,\lambda} Y^\kappa M^\lambda+Y^{-1}.
\end{equation}
The constant is independent of $I$, $M$ and $\gamma$.
\end{lemma}

\begin{proof}
By complex conjugation we can suppose $\gamma>0$.  For $f(x)=\gamma x^\theta$ set
\[
 s=1-\theta>0,\qquad y=\theta\gamma>0.
\]
The derivatives agree exactly with the model in
\cite[Section~3.3, (3.3.3)]{GrahamKolesnikVanDerCorput}.  Indeed,
\[
 f'(x)=yx^{-s},\qquad
 f^{(j+1)}(x)=(-1)^j s(s+1)\cdots(s+j-1)yx^{-s-j}
 \quad(j\geq0),
\]
with the empty product equal to $1$.  The parameter in the definition
of an exponent pair is
\[
 yM^{-s}=\theta\gamma M^{\theta-1}=\theta Y.
\]
On a half-open interval $(a,b]\subseteq[M,2M]$,
\cite[Equation~(3.3.4), p.~31]{GrahamKolesnikVanDerCorput} gives
\begin{align*}
 \left|\sum_{a<m\leq b}e(f(m))\right|
 &\ll_{\theta,\kappa,\lambda}
 (yM^{-s})^\kappa M^\lambda+y^{-1}M^s\\
 &=(\theta Y)^\kappa M^\lambda+(\theta Y)^{-1}\\
 &\ll_{\theta,\kappa,\lambda}Y^\kappa M^\lambda+Y^{-1}.
\end{align*}
This definition allows every $y>0$.  In particular we retain the
second term even when the first derivative is small.

If $I\cap\mathbb Z$ is nonempty, let $a,b$ be its first and last integers.
Then
\[
 \sum_{m\in I\cap\mathbb Z}e(f(m))=e(f(a))+\sum_{a<m\leq b}e(f(m)).
\]
The extra term has modulus $1$.  For $Y\leq1$ we have $Y^{-1}\geq1$,
and for $Y\geq1$ we have $Y^\kappa M^\lambda\geq1$.
This also covers a single integer.  The empty sum is zero.
\end{proof}

For the explicit estimate we use the classical pair $(1/2,1/2)$.
The following direct proof is an application of the Kusmin--Landau
and second-derivative estimates; see Graham and Kolesnik
\cite[Theorems~2.1--2.2]{GrahamKolesnikVanDerCorput}.

\begin{lemma}
\label{lem:classical-uniform}
Fix $0<\theta<1$.  If $M\geq1$, $\gamma\ne0$, and
$I\subseteq[M,2M]$ is an interval, then, with
$Y=|\gamma|M^{\theta-1}$,
\begin{equation}
  \sum_{m\in I\cap\mathbb Z}e(\gamma m^\theta)
  \ll_\theta (MY)^{1/2}+Y^{-1}.
  \label{eq:classical-uniform}
\end{equation}
The implied constant is independent of $M$, $\gamma$, and $I$.
\end{lemma}

\begin{proof}
Put $f(x)=\gamma x^\theta$ and $c_\theta=1/(4\theta)$.
For $M\leq x\leq2M$,
\begin{align*}
  f'(x)&=\gamma\theta x^{\theta-1},
  &\theta2^{\theta-1}Y&\leq|f'(x)|\leq\theta Y,\\
  f''(x)&=\gamma\theta(\theta-1)x^{\theta-2},
  &\theta(1-\theta)2^{\theta-2}\frac YM
    &\leq|f''(x)|\leq\theta(1-\theta)\frac YM.
\end{align*}
We may use half-open intervals with integral endpoints as in the
preceding proof.  The endpoint term is absorbed by $(MY)^{1/2}+Y^{-1}$.
Write $\|t\|=\min_{a\in\mathbb Z}|t-a|$.

\smallskip
\noindent\emph{The range $0<Y\leq c_\theta$.}
The derivative $f'$ is monotone because $f''$ has constant sign.
Moreover,
\[
  0<\theta2^{\theta-1}Y\leq|f'(x)|
  \leq\theta c_\theta=\frac14.
\]
Thus its distance to the nearest integer satisfies
\[
  \|f'(x)\|=|f'(x)|\geq\theta2^{\theta-1}Y
  \qquad (x\in I).
\]
The Kusmin--Landau estimate
\cite[Chapter~2, Theorem~2.1]{GrahamKolesnikVanDerCorput} gives
\[
  \left|\sum_{m\in I\cap\mathbb Z}e(f(m))\right|
  \ll \bigl(\theta2^{\theta-1}Y\bigr)^{-1}
  \ll_\theta Y^{-1}
  \leq (MY)^{1/2}+Y^{-1}.
\]

\smallskip
\noindent\emph{The range $Y>c_\theta$.}
Since $I$ has length at most $M$, the second-derivative estimate
\cite[Chapter~2, Theorem~2.2]{GrahamKolesnikVanDerCorput}, with
\[
  \Lambda=\theta(1-\theta)2^{\theta-2}\frac YM,
  \qquad
  \Lambda\leq|f''(x)|\leq2^{2-\theta}\Lambda,
\]
gives
\begin{align*}
  \left|\sum_{m\in I\cap\mathbb Z}e(f(m))\right|
  &\ll_\theta M\Lambda^{1/2}+\Lambda^{-1/2}\\
  &\ll_\theta
       M\left(\frac YM\right)^{1/2}
       +\left(\frac YM\right)^{-1/2}\\
  &=M^{1/2}Y^{1/2}+M^{1/2}Y^{-1/2}.
\end{align*}
To compare these two terms, use $Y>c_\theta$ to obtain
\[
  M^{1/2}Y^{-1/2}
   =M^{1/2}Y^{1/2}\,Y^{-1}
   \leq c_\theta^{-1}M^{1/2}Y^{1/2}
   =4\theta M^{1/2}Y^{1/2}.
\]
Consequently,
\begin{align*}
  \left|\sum_{m\in I\cap\mathbb Z}e(f(m))\right|
  &\ll_\theta(1+4\theta)M^{1/2}Y^{1/2}\\
  &\ll_\theta (MY)^{1/2}
   \leq (MY)^{1/2}+Y^{-1}.
\end{align*}
Both tests use bounds valid on the whole of $[M,2M]$.
\end{proof}

\section{Two estimates for bilinear sums}
\label{sec:type-two}

We apply two classical bilinear methods to the monomial phase
$\alpha m^\theta n^\theta$. The first estimate uses the double large sieve on a rectangle.
We then impose $X<mn\leq2X$ at a logarithmic cost.
The second estimate keeps the product condition throughout and
restricts the differences before estimating the resulting phase.

\begin{lemma}
\label{lem:iwaniec-kowalski}
Let $M,N\geq1$ and $F,G>0$.  Suppose that the real-valued,
continuously differentiable functions $h$ and $g$, defined on
$[M,2M]$ and $[N,2N]$, satisfy
\[
  |h(x)|\leq C_0F,\quad |g(y)|\leq C_0G,\qquad
  |h'(x)|\geq F/M,\quad |g'(y)|\geq G/N.
\]
For arbitrary complex coefficients $a_m,b_n$,
\begin{equation}\label{eq:iwaniec-kowalski}
  \left|\sum_{m\sim M}\sum_{n\sim N}a_mb_ne(h(m)g(n))\right|
  \ll_{C_0}
  \left(\frac{(FG+M)(FG+N)}{FG}\right)^{1/2}
  \|a\|_2\|b\|_2,
\end{equation}
where $\|a\|_2^2=\sum_{m\sim M}|a_m|^2$ and similarly for $b$.
\end{lemma}

This is the estimate in Iwaniec and Kowalski
\cite[Corollary~7.4, p.~173]{IwaniecKowalskiAnalyticNumberTheory},
with the constants in the size bounds made explicit through $C_0$.
Indeed, the mean value theorem gives the separation bounds
\[
 |h(m)-h(m')|\geq(F/M)|m-m'|,\qquad
 |g(n)-g(n')|\geq(G/N)|n-n'|.
\]
To impose $mn\leq Z$, we must end the $n$-sum at a different point
in each row.  The next lemma shows how to do this with a single
logarithmic factor.

We use a standard dyadic truncation argument of
Rademacher--Menshov type.  For the corresponding logarithmic norm
bound for triangular projections, see Chobanyan, Levental and Salehi
\cite[Theorems~3.1 and~4.1]{ChobanyanLeventalSalehiMenshovRademacher}.
We give a direct proof for the row-dependent cutoffs needed here.

\begin{lemma}
\label{lem:product-cutoff}
Let $M,N\geq1$ and let $K_{m,n}$ be a complex array on $m\sim M$, $n\sim N$.
Suppose that, for all complex coefficient sequences,
\[
  \left|\sum_{m\sim M,n\sim N}a_mb_nK_{m,n}\right|
  \leq \mathcal K\|a\|_2\|b\|_2.
\]
Then, for every real $Z$, the same sum restricted by $mn\leq Z$
is bounded by
$O(\mathcal K\log(2N)\|a\|_2\|b\|_2)$.
The same conclusion holds with a restriction $Z_1<mn\leq Z_2$.
\end{lemma}

\begin{proof}
List the integers in $(N,2N]$ as $n_1<\cdots<n_L$.
If $L=0$, the sum is empty.  Assume $L\geq1$ and put
\[
  t_m:=\#\{i\in\{1,\ldots,L\}:mn_i\leq Z\}.
\]
Since $m>0$ and the $n_i$ are increasing,
\[
  mn_i\leq Z\iff i\leq t_m,\qquad
  \sum_{\substack{m\sim M,\ n\sim N\\mn\leq Z}}a_mb_nK_{m,n}
  =\sum_{m\sim M}a_m\sum_{i=1}^{t_m}b_{n_i}K_{m,n_i}.
\]

\smallskip
\noindent\emph{Decomposing each prefix.}
Write $J_0=\lfloor\log_2L\rfloor$.  The binary expansion of $t_m$ is
\[
  t_m=\sum_{j=0}^{J_0}\varepsilon_{m,j}2^j,
  \qquad \varepsilon_{m,j}\in\{0,1\}.
\]
For each $j$ with $\varepsilon_{m,j}=1$, define
\[
  r_{m,j}:=\sum_{h=j+1}^{J_0}\varepsilon_{m,h}2^h,\qquad
  J_{m,j}:=\{r_{m,j}+1,\ldots,r_{m,j}+2^j\}.
\]
The integer $r_{m,j}$ is divisible by $2^j$.  Reading the nonzero
binary digits from largest to smallest therefore gives the disjoint union
\[
  \{1,\ldots,t_m\}
  =\bigsqcup_{\substack{0\leq j\leq J_0\\\varepsilon_{m,j}=1}}J_{m,j}.
\]
For example,
\[
  13=8+4+1,\qquad
  \{1,\ldots,13\}=\{1,\ldots,8\}\sqcup\{9,\ldots,12\}\sqcup\{13\}.
\]
For $t_m=0$, the union is empty.  Each row thus selects at most one
interval of each length $2^j$.

\smallskip
\noindent\emph{Estimating one level.}
Fix $j$, and let $\mathcal J_j$ be the aligned index intervals
\[
  J=\{a2^j+1,\ldots,(a+1)2^j\}\subseteq\{1,\ldots,L\},
  \qquad a\in\mathbb Z_{\geq0}.
\]
For $J\in\mathcal J_j$, let
\[
  R_J:=\{m\sim M:\varepsilon_{m,j}=1,\ J_{m,j}=J\}.
\]
Distinct intervals in $\mathcal J_j$ are disjoint.  Their row sets are
also disjoint, since a row selects at most one interval at this level.
Thus, for distinct $J,J'\in\mathcal J_j$,
\[
  J\cap J'=\varnothing,\qquad R_J\cap R_{J'}=\varnothing.
\]
Apply the assumed rectangular bound with coefficients
$a_m\mathbf1_{m\in R_J}$ and $b_{n_i}\mathbf1_{i\in J}$, setting all
other coefficients equal to zero.  It gives
\[
  \left|\sum_{m\in R_J}\sum_{i\in J}a_mb_{n_i}K_{m,n_i}\right|
  \leq\mathcal K
      \left(\sum_{m\in R_J}|a_m|^2\right)^{1/2}
      \left(\sum_{i\in J}|b_{n_i}|^2\right)^{1/2}.
\]
Summing over $J$ and applying Cauchy--Schwarz yields
\begin{align*}
  &\left|\sum_{J\in\mathcal J_j}
       \sum_{m\in R_J}\sum_{i\in J}a_mb_{n_i}K_{m,n_i}\right|\\
  &\quad\leq\mathcal K\sum_{J\in\mathcal J_j}
      \left(\sum_{m\in R_J}|a_m|^2\right)^{1/2}
      \left(\sum_{i\in J}|b_{n_i}|^2\right)^{1/2}\\
  &\quad\leq\mathcal K
      \left(\sum_{J\in\mathcal J_j}\sum_{m\in R_J}|a_m|^2\right)^{1/2}
      \left(\sum_{J\in\mathcal J_j}\sum_{i\in J}|b_{n_i}|^2\right)^{1/2}\\
  &\quad\leq\mathcal K
      \left(\sum_{m\sim M}|a_m|^2\right)^{1/2}
      \left(\sum_{i=1}^L|b_{n_i}|^2\right)^{1/2}
   =\mathcal K\|a\|_2\|b\|_2.
\end{align*}
The last inequality uses the two disjointness properties separately.

\smallskip
\noindent\emph{Summing the levels.}
The prefix decomposition gives the exact identity
\[
  \sum_{\substack{m\sim M,\ n\sim N\\mn\leq Z}}a_mb_nK_{m,n}
  =\sum_{j=0}^{J_0}\sum_{J\in\mathcal J_j}
        \sum_{m\in R_J}\sum_{i\in J}a_mb_{n_i}K_{m,n_i}.
\]
There are $J_0+1$ levels, and
\[
  L=\lfloor2N\rfloor-\lfloor N\rfloor\leq N+1\leq2N,\qquad
  J_0+1\leq1+\log_2(2N)\ll\log(2N).
\]
It follows that
\[
  \left|\sum_{\substack{m\sim M,\ n\sim N\\mn\leq Z}}a_mb_nK_{m,n}\right|
  \leq(J_0+1)\mathcal K\|a\|_2\|b\|_2
  \ll\mathcal K\log(2N)\|a\|_2\|b\|_2.
\]

Finally, for $Z_1<Z_2$,
\[
  \mathbf1_{Z_1<mn\leq Z_2}
  =\mathbf1_{mn\leq Z_2}-\mathbf1_{mn\leq Z_1}.
\]
Hence the triangle inequality and the two prefix bounds give
\begin{align*}
  \left|\sum_{\substack{m\sim M,\ n\sim N\\Z_1<mn\leq Z_2}}
          a_mb_nK_{m,n}\right|
  &\leq\sum_{\nu=1}^2
    \left|\sum_{\substack{m\sim M,\ n\sim N\\mn\leq Z_\nu}}
          a_mb_nK_{m,n}\right|\\
  &\ll\mathcal K\log(2N)\|a\|_2\|b\|_2.
\end{align*}
The indicator identity retains the strict lower endpoint exactly.
The rectangular hypothesis allows arbitrary coefficients, so no interval
structure is required of the row sets $R_J$.
\end{proof}

The next lemma specializes the Iwaniec--Kowalski estimate
\cite[Corollary~7.4, p.~173]{IwaniecKowalskiAnalyticNumberTheory}
to $\alpha m^\theta n^\theta$ and applies the standard truncation in
Lemma~\ref{lem:product-cutoff}.

\begin{lemma}
\label{lem:uniform-bilinear}
Let $0<\theta<1$, $\alpha\ne0$, $X\geq2$, and $MN\asymp X$,
where $M,N\geq1$.  Put $T=|\alpha|X^\theta$ and
\[
  \mathcal B(M,N)
  :=\sum_{\substack{m\sim M,n\sim N\\X<mn\leq2X}}
       a_mb_ne(\alpha m^\theta n^\theta).
\]
For arbitrary complex coefficients,
\begin{equation}\label{eq:uniform-bilinear-norm}
  |\mathcal B(M,N)|
  \ll_\theta\log(2N)
    \left(T+M+N+\frac{MN}{T}\right)^{1/2}\|a\|_2\|b\|_2.
\end{equation}
If $|a_m|,|b_n|\leq CX^\rho$ and
$X^{1/3}\ll M,N\ll X^{2/3}$, then for every $\varepsilon>0$,
\begin{equation}\label{eq:uniform-bilinear}
  \mathcal B(M,N)
  \ll_{\theta,C,\varepsilon}X^{2\rho+\varepsilon}
  \left((XT)^{1/2}+X^{5/6}+XT^{-1/2}\right).
\end{equation}
All constants are independent of $\alpha$, and may depend on the
fixed comparison constants in the scale assumptions.  Additional
restrictions on either variable separately may be absorbed into
the coefficients.
\end{lemma}

\begin{proof}
Take
\[
  h(x)=\sgn(\alpha)|\alpha|^{1/2}x^\theta,\qquad
  g(y)=|\alpha|^{1/2}y^\theta,
\]
and choose
\[
 F=\theta 2^{\theta-1}|\alpha|^{1/2}M^\theta,\qquad
 G=\theta 2^{\theta-1}|\alpha|^{1/2}N^\theta.
\]
Since $0<\theta<1$, we have
\[
  |h'(x)|\geq\theta|\alpha|^{1/2}(2M)^{\theta-1}=F/M,
  \qquad |h(x)|\leq(2/\theta)F.
\]
The same calculation applies to $g$.  Since $MN\asymp X$,
\[
 FG=\theta^2 2^{2\theta-2}|\alpha|(MN)^\theta
 \asymp_\theta |\alpha|X^\theta=T.
\]
Thus the factor in Lemma~\ref{lem:iwaniec-kowalski} is comparable to
\[
  \left(\frac{(T+M)(T+N)}{T}\right)^{1/2}
  =\left(T+M+N+\frac{MN}{T}\right)^{1/2}.
\]
Apply Lemma~\ref{lem:product-cutoff} with
$K_{m,n}=e(\alpha m^\theta n^\theta)$ to obtain
\eqref{eq:uniform-bilinear-norm}.
If $|a_m|,|b_n|\leq CX^\rho$, then
\[
 \|a\|_2^2\leq 2MC^2 X^{2\rho},\qquad
 \|b\|_2^2\leq 2NC^2 X^{2\rho}.
\]
Using $MN\asymp X$ and $\log(2N)\ll_\varepsilon X^\varepsilon$, we get
\begin{align*}
 |\mathcal B(M,N)|
 &\ll_{\theta,C,\varepsilon} X^{2\rho+\varepsilon}
       (XT+XM+XN+X^2/T)^{1/2}\\
 &\leq X^{2\rho+\varepsilon}
       \bigl((XT)^{1/2}+(XM)^{1/2}+(XN)^{1/2}+XT^{-1/2}\bigr).
\end{align*}
Since $M,N\ll X^{2/3}$, both middle terms are
$\ll (X\cdot X^{2/3})^{1/2}=X^{5/6}$.
\end{proof}

\subsection*{Restricting the differences}

If we square the entire inner sum over $n\sim N$, the difference
$|n_1-n_2|$ can be of order $N$.  Instead we divide this range
into intervals of length at most $H$ and square each sum separately.
The gain is a smaller derivative parameter.  The cost is a larger
diagonal term.

The localization used below is a standard bilinear
exponent-pair argument; compare Liu and Wu
\cite[proof of Lemma~3.1, (3.12)--(3.15), pp.~170--171]
{LiuWuLargePrimeFactor}.

\begin{lemma}\label{lem:short}
Let $\mathcal B(M,N)$ be as in Lemma~\ref{lem:uniform-bilinear}, with
$MN\asymp X$ and $|a_m|,|b_n|\leq CX^\rho$, $\rho\geq0$.
For every integer $1\leq H\leq N$ and every exponent pair
$(\kappa,\lambda)$,
\begin{equation}\label{eq:short}
 |\mathcal B(M,N)|^2
 \ll X^{2+4\rho}
 \left\{\frac1H+
 M^{\lambda-1}\left(\frac{TH}{X}\right)^\kappa
 +\frac{N\log(2H)}{HT}\right\}.
\end{equation}
The constant depends only on $\theta,\kappa,\lambda,C$ and the
comparison constants for $MN\asymp X$.
\end{lemma}

\begin{proof}
For $1\leq j\leq\lceil N/H\rceil$, take
\[
 I_j=(N+(j-1)H,\ \min\{N+jH,2N\}].
\]
The intervals are disjoint, their union is $(N,2N]$, and their number
is at most $N/H+1\leq2N/H$.  In particular the last interval may
be shorter than $H$.

\smallskip
\noindent\emph{The cost of splitting.}
We apply Cauchy--Schwarz to the two indices $m,j$ together.  Since
\[
 \sum_{m\sim M}\sum_j|a_m|^2
 \leq (2M)(2N/H)C^2X^{2\rho},
\]
we obtain
\begin{align*}
 |\mathcal B(M,N)|^2
 &=\left|\sum_{m\sim M}\sum_j a_m
    \sum_{\substack{n\in I_j\\X<mn\leq2X}}
       b_ne(\alpha m^\theta n^\theta)\right|^2\\
 &\leq\frac{4C^2MN}{H}X^{2\rho}
   \sum_{m\sim M}\sum_j
   \left|\sum_{\substack{n\in I_j\\X<mn\leq2X}}
       b_ne(\alpha m^\theta n^\theta)\right|^2.
\end{align*}
For each $m,j$ the square on the right is
\[
 \sum_{\substack{n_1,n_2\in I_j\\
        X<mn_1\leq2X,\ X<mn_2\leq2X}}
 b_{n_1}\overline{b_{n_2}}\,
 e\bigl(\alpha m^\theta(n_1^\theta-n_2^\theta)\bigr).
\]
For fixed $n_1,n_2$, the simultaneous restrictions on $m$ are
\[
  m\in J(n_1,n_2)
  :=(M,2M]\cap(X/n_1,2X/n_1]\cap(X/n_2,2X/n_2].
\]
This intersection is an interval or is empty.  For each pair
$(n_1,n_2)$ there is at most one $j$ with $n_1,n_2\in I_j$.
We sum over $m$ first, take absolute values, and only then enlarge
the set of pairs to $|n_1-n_2|\leq H$.  Thus
\begin{equation}\label{eq:short-square}
 |\mathcal B(M,N)|^2
 \ll_C \frac{MN}{H}X^{4\rho}
 \sum_{\substack{n_1,n_2\sim N\\|n_1-n_2|\leq H}}
 \left|\sum_{m\in J(n_1,n_2)\cap\mathbb Z}
 e\bigl(\alpha m^\theta(n_1^\theta-n_2^\theta)\bigr)\right|.
\end{equation}
There is no further factor counting the intervals.

\smallskip
\noindent\emph{The diagonal.}
When $n_1=n_2$ the inner phase vanishes.  There are at most $2N$
choices of $n_1$, and at most $2M$ integers in each intersection.
After removing the common factor $X^{4\rho}$, this contributes
\[
 \ll \frac{MN}{H}\cdot MN\asymp \frac{X^2}{H}.
\]

\smallskip
\noindent\emph{The off-diagonal terms.}
Write $h=|n_1-n_2|$, so $1\leq h\leq H$.
The mean-value theorem gives
\[
  |n_1^\theta-n_2^\theta|=\theta h\xi^{\theta-1}
  \qquad\text{for some }\xi\in(N,2N].
\]
Since $\theta-1<0$,
\[
  \theta2^{\theta-1}hN^{\theta-1}
  \leq|n_1^\theta-n_2^\theta|
  \leq\theta hN^{\theta-1}.
\]
Apply Lemma~\ref{lem:pure-power-exponent-pair} with coefficient
$\gamma=\alpha(n_1^\theta-n_2^\theta)$ and interval $J(n_1,n_2)$.
Its derivative parameter satisfies
\begin{align*}
  Y&=|\alpha|\,|n_1^\theta-n_2^\theta|M^{\theta-1}\\
   &\asymp_\theta|\alpha|hN^{\theta-1}M^{\theta-1}
    =|\alpha|h(MN)^{\theta-1}\\
   &\asymp_\theta|\alpha|hX^{\theta-1}
    =\frac{Th}{X}.
\end{align*}
For fixed $h$, there are at most $2(N+1)\leq4N$ ordered pairs,
because each choice of the smaller integer gives at most the two orders.
Consequently the inner sum in \eqref{eq:short-square} is
\[
 \ll_{\theta,\kappa,\lambda}
 M^\lambda\left(\frac{Th}{X}\right)^\kappa+\frac{X}{Th}.
\]
We estimate the two contributions separately, still omitting $X^{4\rho}$.
Since $\sum_{h\leq H}h^\kappa\leq H^{1+\kappa}$, the first is bounded by
a constant times
\begin{align*}
 \frac{MN}{H}N M^\lambda\left(\frac TX\right)^\kappa
             \sum_{h\leq H}h^\kappa
 &\leq M^{1+\lambda}N^2\left(\frac{TH}{X}\right)^\kappa\\
 &=(MN)^2M^{\lambda-1}\left(\frac{TH}{X}\right)^\kappa\\
 &\ll X^2M^{\lambda-1}\left(\frac{TH}{X}\right)^\kappa.
\end{align*}
For the second contribution,
\begin{align*}
 \frac{MN}{H}N\sum_{h\leq H}\frac{X}{Th}
 &\leq \frac{MN^2X}{HT}(1+\log H)\\
 &\ll X^2\frac{N\log(2H)}{HT}.
\end{align*}
Adding the diagonal and restoring $X^{4\rho}$ proves \eqref{eq:short}.
\end{proof}

Taking an interval as long as the entire $n$-range illustrates the
effect of $H$.  For $H=\lfloor N\rfloor\asymp N$ the three terms
in \eqref{eq:short}, apart from the logarithm, have sizes
\[
 \frac1N,\qquad M^{\lambda-1}(T/M)^\kappa,\qquad \frac1T,
\]
since $TN/X\asymp T/M$.  Replacing $N$ by a shorter length $H$
reduces the middle term by a factor $(H/N)^\kappa$, at the cost of
multiplying the other two by $N/H$.  We now choose where to stop.

\subsection*{Choosing the interval length}

The product restriction is unchanged when we exchange the two
variables and their coefficients.  We take $M\geq N$ so that the
one-dimensional estimate acts on the longer variable.

The powers of $X$ and $T$ in the two branches below already
occur, after specialization, in the classical monomial estimates for
rectangular sums of Liu and Wu
\cite[Lemma~3.1, (3.10)--(3.11), pp.~170--171]{LiuWuLargePrimeFactor}.
The exponent-pair term is also recorded by Cao and Zhai
\cite[Lemma~4.5, p.~15]{CaoZhaiConditionalResults}.

\begin{lemma}\label{lem:balanced}
Under the assumptions of Lemma~\ref{lem:short}, suppose also that
\[
 X^{1/3}\ll M,N\ll X^{2/3}.
\]
With $W$ defined by \eqref{eq:W}, for every $\varepsilon>0$ we have
\begin{equation}\label{eq:balanced}
 |\mathcal B(M,N)|\ll X^{2\rho+\varepsilon} W(X,T).
\end{equation}
The implied constant may depend on the scale comparisons, $C$,
$\theta,\kappa,\lambda$ and $\varepsilon$, and is uniform in $\alpha$.
\end{lemma}

\begin{proof}
The first bound, from Lemma~\ref{lem:uniform-bilinear}, is
\begin{equation}\label{eq:first}
 |\mathcal B(M,N)|\ll X^{2\rho+\varepsilon}
 \left(X^{5/6}+XT^{-1/2}+(XT)^{1/2}\right).
\end{equation}
If $T\leq X^{1/2}$, then $(XT)^{1/2}\leq X^{3/4}\leq X^{5/6}$.
This already proves \eqref{eq:balanced} in that range.

Now let $T\geq X^{1/2}$.  Since $M\geq N$ and $MN\asymp X$,
\[
 M\gg X^{1/2},\qquad N\ll X^{1/2}\leq T.
\]
The last term of \eqref{eq:short} is therefore
$\ll H^{-1}\log(2X)$.  Also, $\lambda\leq1$ gives
\[
 M^{\lambda-1}\left(\frac{TH}{X}\right)^\kappa
 \ll X^{-(1+2\kappa-\lambda)/2}T^\kappa H^\kappa.
\]
Taking square roots and using $(\log(2X))^{1/2}\ll_\varepsilon X^\varepsilon$,
we get
\begin{equation}\label{eq:balance}
 |\mathcal B(M,N)|\ll X^{1+2\rho+\varepsilon}
 \left(H^{-1/2}
   +X^{-(1+2\kappa-\lambda)/4}T^{\kappa/2}H^{\kappa/2}\right).
\end{equation}

\smallskip
\noindent\emph{Balancing the terms.}
Let $H_0$ be the positive real value for which the two terms are equal.
Squaring and multiplying by $H_0$ gives
\[
 H_0^{1+\kappa}=X^{(1+2\kappa-\lambda)/2}T^{-\kappa}.
\]
By \eqref{eq:A},
\[
 d=\frac{1+2\kappa-\lambda}{2(1+\kappa)},\qquad
 2u=\frac{\kappa}{1+\kappa}.
\]
It follows that
\begin{equation}\label{eq:H}
 H_0=X^dT^{-2u},\qquad XH_0^{-1/2}=X^{1-d/2}T^u.
\end{equation}

\smallskip
\noindent\emph{Enforcing $1\leq H\leq N$.}
If $H_0<1$, the trivial bound gives
\[
 |\mathcal B(M,N)|\ll X^{2\rho}MN
 \ll X^{1+2\rho}\leq X^{2\rho}XH_0^{-1/2}.
\]
Otherwise choose $H=\lfloor\min\{H_0,N\}\rfloor$.  Then
\[
 \tfrac12\min\{H_0,N\}\leq H\leq H_0.
\]
The second term in parentheses in \eqref{eq:balance} is nondecreasing
in $H$, so it is at most its value $H_0^{-1/2}$ at $H_0$.
For the first term we have
\[
 XH^{-1/2}\ll XH_0^{-1/2}+XN^{-1/2}
 \ll X^{1-d/2}T^u+X^{5/6},
\]
since $N\gg X^{1/3}$.  In either case
\[
 |\mathcal B(M,N)|\ll X^{2\rho+\varepsilon}
  \left(X^{5/6}+X^{1-d/2}T^u\right).
\]
We may add $XT^{-1/2}$ to this bound.  Taking the smaller of the
result and \eqref{eq:first} proves \eqref{eq:balanced}.
\end{proof}

For the classical pair $(1/2,1/2)$ the calculation is particularly
simple.  The terms in \eqref{eq:balance} are
\[
 H^{-1/2},\qquad X^{-3/8}T^{1/4}H^{1/4}.
\]
Equating them gives
\[
 H_0^{3/4}=X^{3/8}T^{-1/4},\qquad
 H_0=X^{1/2}T^{-1/3},\qquad XH_0^{-1/2}=X^{3/4}T^{1/6}.
\]
As $T$ runs from $X^{1/2}$ to $X^{3/2}$, the preferred length
decreases from $X^{1/3}$ to $1$.  This explains the range of the
explicit high-frequency estimate.

\section{Type-I regrouping}
\label{sec:type-one}

We now apply the bilinear estimates to the three sums in
Lemma~\ref{lem:vaughan-muk}.  For every frequency we take
\[
  U=V=X^{1/3},\qquad UV=X^{2/3}.
\]
The decomposition in Lemma~\ref{lem:vaughan-muk} is
\[
  N_{k,\theta}(X,\alpha)=-\Sigma_1-\Sigma_2-\Sigma_3.
\]
We first check the ranges of the first two sums.  In $\Sigma_1$,
\[
  m,n>X^{1/3},\quad mn\leq2X
  \quad\Longrightarrow\quad
  m\leq\frac{2X}{n}<2X^{2/3},\qquad
  n\leq\frac{2X}{m}<2X^{2/3}.
\]
In $\Sigma_2$,
\[
  X^{1/3}<m\leq X^{2/3},\quad X<mn\leq2X
  \quad\Longrightarrow\quad
  X^{1/3}\leq\frac Xm<n\leq\frac{2X}{m}<2X^{2/3}.
\]
For any nonempty dyadic block $m\sim M$, $n\sim N$ in either sum,
\[
  X<mn\leq4MN,\qquad MN<mn\leq2X,
\]
and hence
\[
  \frac X4<MN\leq2X,\qquad
  \frac12X^{1/3}<M,N<2X^{2/3}.
\]
We use the standard fixed-order divisor bound $\tau_q(n)\ll_{q,\rho}n^\rho$
for every $\rho>0$.  To see this, fix a prime $p$.  For $a\geq0$,
\[
 \tau_q(p^a)=\binom{a+q-1}{q-1},\qquad
 \frac{\tau_q(p^{a+1})}{p^\rho\tau_q(p^a)}
   =\frac{a+q}{p^\rho(a+1)}\leq\frac{q}{p^\rho}.
\]
If $p^\rho\geq q$, the sequence $\tau_q(p^a)p^{-a\rho}$ decreases
weakly from $1$.  For each smaller prime its successive ratio tends
to $p^{-\rho}<1$.  Multiplicativity therefore gives
\[
 \frac{\tau_q(n)}{n^\rho}
 \leq\prod_{p^\rho<q}\sup_{a\in\mathbb Z_{\geq0}}
    \frac{\tau_q(p^a)}{p^{a\rho}}\ll_{q,\rho}1.
\]
Applying this with $q=2k$ and $q=k$ in \eqref{eq:vaughan-coefficients} gives
\[
  |A(m)|,\ |B(m)|\leq\tau_{2k}(m)\ll_{k,\rho}m^\rho,\qquad
  |\mu_k(n)|\leq\tau_k(n)\ll_{k,\rho}n^\rho.
\]
The coefficient pairs for $\Sigma_1$ and $\Sigma_2$ are respectively
\[
 (A(m),\mu_k(n)),\qquad (B(m),\tau_k(n)).
\]
We set the coefficients to zero outside the separate restrictions
in \eqref{eq:sigma-one} and \eqref{eq:sigma-two}.  Every nonempty
block now satisfies Lemma~\ref{lem:balanced}, with the condition
$X<mn\leq2X$ included.

In $\Sigma_3$, the condition $m\leq X^{1/3}$ gives no lower bound
of order $X^{1/3}$ for $m$.  To find a suitable factor of $n$, we use
\[
  \tau_k(n)=\sum_{\substack{\ell_1,\ldots,\ell_k\geq1\\
                            \ell_1\cdots\ell_k=n}}1.
\]
Substituting this into \eqref{eq:sigma-three}, we obtain
\begin{align*}
  \Sigma_3
  &=\sum_{m\leq U}B(m)
      \sum_{X/m<n\leq2X/m}
       \sum_{\ell_1\cdots\ell_k=n}
          e\bigl(\alpha m^\theta n^\theta\bigr)\\
  &=\sum_{\substack{m,\ell_1,\ldots,\ell_k\geq1\\
                   m\leq U,\ X<m\ell_1\cdots\ell_k\leq2X}}
       B(m)e\bigl(\alpha(m\ell_1\cdots\ell_k)^\theta\bigr).
\end{align*}
Split each coordinate according to the disjoint decomposition
\[
  \mathbb Z_{\geq1}
  =\{1\}\sqcup\bigsqcup_{j\geq0}
          \bigl((2^j,2^{j+1}]\cap\mathbb Z\bigr).
\]
An ordinary interval $(L,2L]$ has scale $L=2^j$.
The singleton $\{1\}$ is assigned scale $1$ and is kept as a separate
block from $(1,2]$.  With $I_M,I_{D_1},\ldots,I_{D_k}$ denoting
the chosen blocks, their contribution is
\begin{equation}
  \mathcal C
  :=\sum_{\substack{m\in I_M\cap[1,U],\ \ell_i\in I_{D_i}\\
                    X<m\ell_1\cdots\ell_k\leq2X}}
      B(m)e\bigl(\alpha(m\ell_1\cdots\ell_k)^\theta\bigr).
  \label{eq:type-one-multilinear}
\end{equation}
All coordinates are integers.  In particular, $M\leq m\leq X^{1/3}$.
Each coordinate is at most $2X$, so the number of possible blocks is
$O_k((\log(2X))^{k+1})$.

A singleton contributes $1$ to both the product of the coordinates
and the product of their scales.  We may omit it when choosing groups.
We keep $(1,2]$, since its only integer is $2$.

We record the following elementary grouping observation.

We compare the scales with powers of their own product.  This makes
the two thresholds complementary and gives an exact rule at either
endpoint.

\begin{lemma}
\label{lem:one-third-grouping}
Put
\[
  Q_0:=MD_1\cdots D_k.
\]
Suppose $X\geq 2^{2(k+1)}$.  For every nonempty block in
\eqref{eq:type-one-multilinear},
\[
  2^{-(k+1)}X<Q_0\leq2X.
\]
After deleting singleton coordinates, exactly one of the following alternatives holds.
\begin{enumerate}
  \item the scales can be divided into two nonempty groups of product scales
  $P$ and $Q$ such that
  \[
    Q_0^{1/3}\leq P,Q\leq Q_0^{2/3},
    \qquad PQ=Q_0.
  \]
  \item there is a unique scale larger than $Q_0^{2/3}$.
\end{enumerate}
In the second case the exceptional scale is one of the $D_j$.
\end{lemma}

\begin{proof}
Choose an integer tuple from the nonempty block.  Each coordinate lies
between its assigned scale and twice that scale, including singleton
coordinates.  Therefore
\[
  Q_0\leq m\ell_1\cdots\ell_k\leq2^{k+1}Q_0.
\]
The product restriction now gives
\[
  X<2^{k+1}Q_0,\qquad Q_0\leq2X,
\]
which proves the stated bounds.  The assumed lower bound on $X$ also gives
\[
  Q_0>2^{-(k+1)}X\geq2^{k+1}>1.
\]

After omitting singleton coordinates, list the remaining scales as
$d_1,\ldots,d_s$.  They satisfy
\[
  d_i\geq1,\qquad \prod_{i=1}^s d_i=Q_0.
\]
In particular, $s\geq1$.  We distinguish three cases.

\smallskip
\noindent\emph{A scale lies between the two thresholds.}
Suppose $Q_0^{1/3}\leq d_j\leq Q_0^{2/3}$.  Put
\[
  P=d_j,\qquad Q=\prod_{i\ne j}d_i=\frac{Q_0}{P}.
\]
Then
\[
  Q_0^{1/3}=\frac{Q_0}{Q_0^{2/3}}
  \leq Q\leq\frac{Q_0}{Q_0^{1/3}}=Q_0^{2/3}.
\]
The first group contains $d_j$.  The complementary group is also
nonempty, because $Q\geq Q_0^{1/3}>1$, whereas an empty product is $1$.
This gives the first alternative.

\smallskip
\noindent\emph{Every scale is below the lower threshold.}
Suppose $d_i<Q_0^{1/3}$ for every $i$.  Since
\[
  1<Q_0^{1/3}<Q_0=\prod_{i=1}^s d_i,
\]
there is a smallest index $r$ such that
\[
  \prod_{i=1}^{r-1}d_i<Q_0^{1/3},
  \qquad
  P:=\prod_{i=1}^{r}d_i\geq Q_0^{1/3}.
\]
By minimality and the upper bound for $d_r$,
\[
  P=\left(\prod_{i=1}^{r-1}d_i\right)d_r
       <Q_0^{1/3}Q_0^{1/3}=Q_0^{2/3}.
\]
Thus the complementary product satisfies
\[
  Q:=\prod_{i=r+1}^{s}d_i=\frac{Q_0}{P},
  \qquad Q_0^{1/3}<Q\leq Q_0^{2/3}.
\]
In particular, $Q>1$, so $r<s$ and both groups are nonempty.
Again the first alternative holds.

\smallskip
\noindent\emph{A scale exceeds the upper threshold.}
The only remaining possibility is $d_j>Q_0^{2/3}$ for some $j$.
If a second scale $d_i$ also exceeded this threshold, then
\[
  Q_0=\prod_{\nu=1}^s d_\nu
      \geq d_i d_j>Q_0^{4/3}>Q_0,
\]
a contradiction.  The long scale is therefore unique.
In any bipartition of the scales, the group containing $d_j$ has
product at least $d_j>Q_0^{2/3}$, since all the other scales are
at least $1$.  Hence this case excludes the first alternative.
The three cases exhaust all possibilities and establish the dichotomy.

Finally, the weighted scale satisfies $M\leq X^{1/3}$.  On the other hand,
\begin{align*}
  Q_0^{2/3}
  &>2^{-2(k+1)/3}X^{2/3}\\
  &=X^{1/3}\left(\frac{X}{2^{2(k+1)}}\right)^{1/3}\\
  &\geq X^{1/3}\geq M.
\end{align*}
Hence only an unweighted coordinate can be long.
\end{proof}

We use the same bound $W(X,T)$ for both alternatives.  In the
long-variable case the two terms inside its minimum will follow
from two different estimates for the same one-dimensional sum.

\begin{lemma}[Type-I estimate]\label{lem:type-one-estimate}
Fix an exponent pair $(\kappa,\lambda)$ and use \eqref{eq:A} and
\eqref{eq:W}.  For $X\geq2$, $T=|\alpha|X^\theta>0$ and
$\varepsilon>0$,
\[
 |\Sigma_3|\ll_{k,\theta,\kappa,\lambda,\varepsilon}
 X^\varepsilon W(X,T).
\]
\end{lemma}

\begin{proof}
For $2\leq X<2^{2(k+1)}$, the whole sum satisfies
\[
 |\Sigma_3|\leq\sum_{mn\leq2X}\tau_{2k}(m)\tau_k(n)
 =\sum_{r\leq2X}\tau_{3k}(r)
 \leq\sum_{r\leq2^{2(k+1)+1}}\tau_{3k}(r)\ll_k1.
\]
Since $W(X,T)\geq X^{5/6}$, we may now assume $X\geq2^{2(k+1)}$.
For each nonempty block we apply Lemma~\ref{lem:one-third-grouping}.

\smallskip
\noindent\emph{The long-variable case.}
Suppose the exceptional scale is $D_j$.  Set
\[
  r=m\prod_{i\ne j}\ell_i,\qquad
  c(r):=\sum_{\substack{m\prod_{i\ne j}\ell_i=r\\
               m\in I_M\cap[1,U],\
               \ell_i\in I_{D_i}\ (i\ne j)}}B(m).
\]
Collecting the tuples with the same $r$ gives the exact identity
\[
  \mathcal C
   =\sum_r c(r)
       \sum_{\ell_j\in I_{D_j}\cap(X/r,2X/r]\cap\mathbb Z}
             e(\alpha r^\theta\ell_j^\theta).
\]
The coefficient estimate $|B(m)|\leq\tau_{2k}(m)$ gives
\begin{align*}
  |c(r)|
  &\leq\sum_{m\prod_{i\ne j}\ell_i=r}\tau_{2k}(m)\\
  &=\sum_{d_1\cdots d_{2k}\prod_{i\ne j}\ell_i=r}1
   =\tau_{3k-1}(r).
\end{align*}
For $k=1$, the product over $i\ne j$ is empty, so this reads
$c(r)=B(r)$ on the permitted range and $|c(r)|\leq\tau_2(r)$.

Only $r$ for which the inner interval is nonempty contribute.  For such
$r$, some $D_j<\ell_j\leq2D_j$ satisfies $X<r\ell_j\leq2X$, whence
\[
  \frac{X}{2D_j}<r\leq\frac{2X}{D_j}.
\]
To bound the total coefficient mass, recall that for an integer $q\geq1$
and a real $R\geq1$,
\begin{align*}
  \sum_{r\leq R}\tau_q(r)
  &=\sum_{d_1\cdots d_q\leq R}1\\
  &\leq R\sum_{d_1,\ldots,d_{q-1}\leq R}\frac1{d_1\cdots d_{q-1}}\\
  &=R\left(\sum_{d\leq R}\frac1d\right)^{q-1}
   \leq R(1+\log R)^{q-1}.
\end{align*}
Here $D_j\leq Q_0\leq2X$, so $R=2X/D_j\geq1$.  Consequently, for
every $\eta>0$,
\[
\begin{aligned}
  \sum_{X/(2D_j)<r\leq2X/D_j}|c(r)|
  &\leq\sum_{r\leq2X/D_j}\tau_{3k-1}(r)\\
  &\leq\frac{2X}{D_j}
       \bigl(1+\log(2X/D_j)\bigr)^{3k-2}
   \ll_{k,\eta}X^\eta\frac{X}{D_j}.
\end{aligned}
\]

For a contributing $r$, the inner phase is $\alpha r^\theta\ell_j^\theta$.
Use the actual interval $I_{D_j}\cap(X/r,2X/r]$ in
Lemma~\ref{lem:pure-power-exponent-pair}.  By $X/2<rD_j\leq2X$,
\begin{equation}\label{eq:longY}
 Y=|\alpha|r^\theta D_j^{\theta-1}
 =\frac{|\alpha|(rD_j)^\theta}{D_j}
 \asymp_\theta \frac{T}{D_j}.
\end{equation}
We suppress dependence on $k,\theta,\kappa,\lambda$ and $\eta$
in the next estimates.  If $T<1$, counting the integers in this interval gives
\[
 |\mathcal C|\ll X^\eta\frac{X}{D_j}\cdot D_j
 \leq X^\eta XT^{-1/2}.
\]
For the rest of the long-variable case suppose $T\geq1$.  The long scale satisfies
\[
 D_j>Q_0^{2/3}>2^{-2(k+1)/3}X^{2/3}.
\]
First, by Lemma~\ref{lem:classical-uniform} and \eqref{eq:longY},
\begin{align*}
 |\mathcal C|
 &\ll X^\eta\frac{X}{D_j}
       \left(T^{1/2}+\frac{D_j}{T}\right)\\
 &=X^\eta\left(\frac{XT^{1/2}}{D_j}+\frac XT\right)\\
 &\ll X^\eta\left((XT)^{1/2}+XT^{-1/2}\right).
\end{align*}
Here $X/D_j\ll_k X^{1/3}\leq X^{1/2}$.

For the second estimate we use the pair $(u,v)=A(\kappa,\lambda)$
on the long variable.  By \eqref{eq:pure} the inner sum is
\[
 \ll (T/D_j)^uD_j^v+D_j/T
 =T^uD_j^{v-u}+D_j/T.
\]
Multiplying by the same coefficient bound gives
\begin{align*}
 |\mathcal C|
 &\ll X^\eta\frac X{D_j}
   \left(T^uD_j^{v-u}+\frac{D_j}T\right)\\
 &=X^\eta\left(XT^uD_j^{-d}+\frac XT\right)\\
 &\ll X^\eta\left(X^{1-2d/3}T^u+XT^{-1/2}\right)\\
 &\leq X^\eta\left(X^{1-d/2}T^u+XT^{-1/2}\right).
\end{align*}
The last comparison uses $d=1+u-v\geq0$.  Taking the smaller of
the two bounds and choosing $\eta=\varepsilon/2$ gives
\[
 |\mathcal C|\ll X^{\varepsilon/2}W(X,T).
\]
The same conclusion holds for $T<1$ by the counting argument above.

\smallskip
\noindent\emph{The balanced case.}
Choose one partition from Lemma~\ref{lem:one-third-grouping} for the
whole block.  This choice depends only on the scales.  We do not sum
over possible partitions.  Restore all singleton coordinates, placing
$m$ in the first group if $m=1$.  Otherwise label the group containing
$m$ first.  Write $J$ for the indices of the $\ell_i$ in this group.
The group scales and the corresponding products are
\[
 P=M\prod_{i\in J}D_i,\qquad Q=\prod_{i\notin J}D_i,\qquad PQ=Q_0,
\]
\[
  p=m\prod_{i\in J}\ell_i,\qquad q=\prod_{i\notin J}\ell_i,\qquad
  pq=m\ell_1\cdots\ell_k.
\]
The group for $q$ is nonempty, so $k-|J|\geq1$.  Define
\[
\begin{aligned}
  a_p&:=\sum_{\substack{m\prod_{i\in J}\ell_i=p\\
          m\in I_M\cap[1,U],\ \ell_i\in I_{D_i}\ (i\in J)}}B(m),\\
  b_q&:=\sum_{\substack{\prod_{i\notin J}\ell_i=q\\
                       \ell_i\in I_{D_i}\ (i\notin J)}}1.
\end{aligned}
\]
For fixed $p,q$, the restrictions on the first group are independent
of those on the second.  With the original coordinate restrictions
understood, we have
\[
  a_pb_q
  =\sum_{\substack{m\prod_{i\in J}\ell_i=p\\
                   \prod_{i\notin J}\ell_i=q}} B(m).
\]
Each ordered tuple determines exactly one pair $(p,q)$.  Since
$m\ell_1\cdots\ell_k=pq$, the only remaining restriction is on $pq$,
and hence
\[
  \mathcal C=\sum_{\substack{p,q\geq1\\X<pq\leq2X}}
                 a_pb_qe(\alpha p^\theta q^\theta).
\]
Removing restrictions in the coefficient sums gives
\begin{align*}
  |a_p|&\leq\sum_{m\prod_{i\in J}\ell_i=p}\tau_{2k}(m)
        =\tau_{2k+|J|}(p),\\
  |b_q|&\leq\sum_{\prod_{i\notin J}\ell_i=q}1
        =\tau_{k-|J|}(q).
\end{align*}
Thus for every $\rho>0$, on the contributing range $p,q\leq2X$,
\[
  |a_p|\ll_{k,\rho}p^\rho\ll_{k,\rho}X^\rho,\qquad
  |b_q|\ll_{k,\rho}q^\rho\ll_{k,\rho}X^\rho.
\]

Each group contains at least one ordinary dyadic coordinate.
Each coordinate is at most twice its scale, so
\[
  P<p\leq2^{k+1}P,\qquad Q<q\leq2^{k+1}Q.
\]
Split these ranges as
\[
  (P,2^{k+1}P]=\bigsqcup_{i=0}^{k}(2^iP,2^{i+1}P],
  \quad
  (Q,2^{k+1}Q]=\bigsqcup_{j=0}^{k}(2^jQ,2^{j+1}Q].
\]
There are at most $(k+1)^2$ resulting sums
\[
  \sum_{\substack{p\sim2^iP,\ q\sim2^jQ\\X<pq\leq2X}}
      a_pb_qe(\alpha p^\theta q^\theta).
\]
Their scales satisfy, by $Q_0\asymp_k X$ and
$Q_0^{1/3}\leq P,Q\leq Q_0^{2/3}$,
\[
  X^{1/3}\ll_k2^iP,2^jQ\ll_k X^{2/3}.
\]
For a nonempty sum the product condition also gives
\[
  X<pq\leq4(2^iP)(2^jQ),\qquad
  (2^iP)(2^jQ)<pq\leq2X.
\]
Thus each nonempty sum satisfies Lemma~\ref{lem:balanced}.  Take
$\rho=\varepsilon/8$ in the coefficient bounds and use
$\varepsilon/4$ in \eqref{eq:balanced}.  This gives
\[
 |\mathcal C|
 \ll (k+1)^2 X^{2\rho+\varepsilon/4} W(X,T)
 =(k+1)^2 X^{\varepsilon/2} W(X,T).
\]

\smallskip
\noindent\emph{Summing the blocks.}
In both cases we have reserved half of $\varepsilon$ for this step.
By the count following \eqref{eq:type-one-multilinear},
\begin{align*}
 |\Sigma_3|&\leq\sum_{\text{blocks}}|\mathcal C|\\
 &\ll_{k,\theta,\kappa,\lambda,\varepsilon}
  (\log(2X))^{k+1}X^{\varepsilon/2}W(X,T)\\
 &\ll_{k,\theta,\kappa,\lambda,\varepsilon} X^\varepsilon W(X,T).
\end{align*}
\end{proof}

\section{From a dyadic interval to the full sum}

We first prove Theorem~\ref{thm:pair}.  The estimate holds at every
frequency, so we can apply it at successively smaller scales without
making a new choice of exponent pair.

\begin{proof}[Proof of Theorem~\ref{thm:pair}]
Take $U=V=X^{1/3}$ in Lemma~\ref{lem:vaughan-muk}.  We have
\[
 |N_{k,\theta}(X,\alpha)|\leq
 |\Sigma_1|+|\Sigma_2|+|\Sigma_3|.
\]
For the first two sums, Section~\ref{sec:type-one} gives
\[
 MN\asymp X,\qquad X^{1/3}\ll M,N\ll X^{2/3},\qquad
 |a_m|,|b_n|\ll_{k,\rho} X^\rho.
\]
Take $\rho=\varepsilon/8$.  On each block, Lemma~\ref{lem:balanced}
with $\varepsilon/4$ bounds the sum by a constant times
\[
 X^{2\rho+\varepsilon/4}W(X,T)=X^{\varepsilon/2}W(X,T).
\]
Each variable has $O(\log(2X))$ possible scales.  Hence
\begin{align*}
 |\Sigma_1|+|\Sigma_2|
 &\ll (\log(2X))^2 X^{\varepsilon/2}W(X,T)\\
 &\ll X^\varepsilon W(X,T).
\end{align*}
Lemma~\ref{lem:type-one-estimate} gives the same bound for $|\Sigma_3|$.
Thus for every $X\geq2$ and every real $\alpha\ne0$,
\begin{equation}\label{eq:dyadic}
 |N_{k,\theta}(X,\alpha)|
 \ll_{k,\theta,\kappa,\lambda,\varepsilon}X^\varepsilon W(X,T).
\end{equation}

\smallskip
\noindent\emph{Changing the scale.}
For $X\geq4$ set
\[
 J=\lfloor\log_2(X/2)\rfloor,\qquad
 Y_j=2^{-j}X,\qquad T_j=|\alpha|Y_j^\theta=2^{-j\theta}T
 \quad(1\leq j\leq J).
\]
Since $2\leq Y_J<4$ and $(Y_J,X]$ is the disjoint union of
$(Y_j,2Y_j]$ for $1\leq j\leq J$,
\begin{align*}
 |S_{k,\theta}(X,\alpha)|
 &\leq \sum_{n\leq Y_J}\tau_k(n)+
       \sum_{j=1}^J|N_{k,\theta}(Y_j,\alpha)|\\
 &\ll 1+X^\varepsilon\sum_{j=1}^J W(Y_j,T_j).
\end{align*}
The ratio $T_j/Y_j=2^{j(1-\theta)}T/X$ increases with $j$ even
though $T_j$ decreases.  This is why we used a bound valid for all
$T_j>0$ in \eqref{eq:dyadic}.

Substitution gives four geometric sequences.
\begin{align*}
 Y_j^{5/6}&=2^{-5j/6}X^{5/6},\\
 Y_jT_j^{-1/2}&=2^{-j(1-\theta/2)}XT^{-1/2},\\
 (Y_jT_j)^{1/2}&=2^{-j(1+\theta)/2}(XT)^{1/2},\\
 Y_j^{1-d/2}T_j^u&=2^{-j(1-d/2+u\theta)}X^{1-d/2}T^u.
\end{align*}
Since $0\leq u\leq1/2$ and $1/2\leq v\leq1$, we have
$0\leq d=1+u-v\leq1$.  All four decay exponents are at least $1/2$.
In particular, both terms inside the minimum decrease by a factor
at most $2^{-j/2}$, whichever is smaller.  Thus
\[
 \sum_{j=1}^J W(Y_j,T_j)
 \leq W(X,T)\sum_{j\geq1}2^{-j/2}
 =\frac{W(X,T)}{\sqrt2-1}.
\]
The initial sum is absorbed since $W(X,T)\geq X^{5/6}$.
For $2\leq X<4$ the initial sum alone suffices.

Finally, counting ordered factorizations as in the proof of
Lemma~\ref{lem:type-one-estimate} gives
\[
 |S_{k,\theta}(X,\alpha)|\leq\sum_{n\leq X}\tau_k(n)
 \leq X(1+\log X)^{k-1}\ll_{k,\varepsilon}X^{1+\varepsilon}.
\]
Taking the smaller of the two bounds proves \eqref{eq:general}.
\end{proof}

\section{Explicit bounds and polynomial frequency ranges}

\begin{proof}[Proof of Theorem~\ref{thm:uniform}]
For $(\kappa,\lambda)=(1/2,1/2)$ the $A$-process gives
\[
 u=\frac{1/2}{2(1+1/2)}=\frac16,\qquad
 v=\frac{1+1/2+1/2}{2(1+1/2)}=\frac23.
\]
Consequently
\[
 d=1+\frac16-\frac23=\frac12,\qquad
 X^{1-d/2}T^u=X^{3/4}T^{1/6}.
\]
Substitution in \eqref{eq:general} gives \eqref{eq:uniform}.
\end{proof}

For the square-root phase, $T=|\alpha|X^{1/2}$.  The three
frequency-dependent terms in \eqref{eq:uniform} become
\[
 XT^{-1/2}=|\alpha|^{-1/2}X^{3/4},\quad
 (XT)^{1/2}=|\alpha|^{1/2}X^{3/4},\quad
 X^{3/4}T^{1/6}=|\alpha|^{1/6}X^{5/6}.
\]
In particular, the last two coincide at $|\alpha|=X^{1/4}$.
For $X^{1/4}\leq|\alpha|\leq X$ we obtain
\[
 |S_{k,1/2}(X,\alpha)|\ll_{k,\varepsilon}
 X^{5/6+\varepsilon}|\alpha|^{1/6}.
\]

The following table records the size of the right-hand side of
\eqref{eq:uniform} up to constants and the factor $X^\varepsilon$.
\[
\begin{array}{c|c}
 \text{Range of }T & \text{Bound}\\ \hline
 0<T\leq1 & X\\
 1<T\leq X^{1/3}& XT^{-1/2}\\
 X^{1/3}<T\leq X^{2/3}& X^{5/6}\\
 X^{2/3}<T\leq X^{3/4}& (XT)^{1/2}\\
 X^{3/4}<T\leq X^{3/2}& X^{3/4}T^{1/6}\\
 T>X^{3/2}& X
\end{array}
\]
The first transition inside the nontrivial range occurs when
$XT^{-1/2}=X^{5/6}$.  The other three follow from
\begin{align*}
 (XT)^{1/2}=X^{5/6}&\iff T=X^{2/3},\\
 (XT)^{1/2}=X^{3/4}T^{1/6}&\iff T=X^{3/4},\\
 X^{3/4}T^{1/6}=X&\iff T=X^{3/2}.
\end{align*}

\begin{proof}[Proof of Theorem~\ref{thm:fixed}]
For fixed $\alpha\ne0$, substituting $T=|\alpha|X^\theta$ gives
\begin{align*}
 XT^{-1/2}&=|\alpha|^{-1/2}X^{1-\theta/2},\\
 (XT)^{1/2}&=|\alpha|^{1/2}X^{(1+\theta)/2},\\
 X^{3/4}T^{1/6}&=|\alpha|^{1/6}X^{3/4+\theta/6}.
\end{align*}
Absorbing the powers of $|\alpha|$ into the implied constant in
\eqref{eq:uniform} gives the exponent
\[
 \max\left\{\frac56,1-\frac\theta2,\,
   \min\left\{\frac{1+\theta}{2},\frac34+\frac\theta6\right\}\right\}.
\]
The difference of the two exponents in the minimum is
\[
 \frac{1+\theta}{2}-\left(\frac34+\frac\theta6\right)
 =\frac{4\theta-3}{12}.
\]
For $\theta\leq3/4$ we therefore compare $(1+\theta)/2$ with the
first two terms.  The relevant differences are
\[
 1-\frac\theta2-\frac56=\frac{1-3\theta}{6},\qquad
 \frac{1+\theta}{2}-\frac56=\frac{3\theta-2}{6}.
\]
They give the first three lines of \eqref{eq:piecewise}.  For $\theta>3/4$,
\[
 1-\frac\theta2<\frac56<\frac78<\frac34+\frac\theta6.
\]
This proves the last line as well.
\end{proof}

\subsection*{Further choices of exponent pair}

For fixed $\alpha\ne0$ one can also use Theorem~\ref{thm:pair} directly.
The extra term then has size
\[
 X^{1-d/2}T^u=|\alpha|^u X^{1-d/2+u\theta}.
\]
Thus each choice of $(\kappa,\lambda)$ gives the exponent
\[
 \max\left\{\frac56,1-\frac\theta2,
 \min\left\{\frac{1+\theta}{2},1-\frac d2+u\theta\right\}\right\}.
\]
For any fixed nonempty family of pairs one may take the infimum
of these exponents, allowing a loss of $\varepsilon$.  Indeed, if
the infimum is $\sigma_0$, fix a pair giving an exponent less than
$\sigma_0+\varepsilon/2$ and use \eqref{eq:general} with $\varepsilon/2$.
The resulting exponent is at most $\sigma_0+\varepsilon$, and the
chosen pair is independent of $X$.

\subsection*{Repeated application of the A-process}

For completeness, we record the classical family obtained by
iterating the $A$-process
\cite[Theorem~3.8, p.~33]{GrahamKolesnikVanDerCorput}, and apply it to
Theorem~\ref{thm:pair}.

For larger $T$ we trade a higher power of $X$ for a lower power of $T$.
Starting from $(u_0,v_0)=(1/2,1/2)$, put
\[
 (u_{r+1},v_{r+1})=A(u_r,v_r),\qquad d_r=1+u_r-v_r.
\]
Theorem~\ref{thm:pair} with input $(u_{r-1},v_{r-1})$ uses the
output pair $(u_r,v_r)$ for $r\geq1$.  From \eqref{eq:A},
\[
 u_{r+1}=\frac{u_r}{2(1+u_r)},\qquad
 d_{r+1}=\frac{d_r+u_r}{2(1+u_r)}.
\]
Taking reciprocals in the first relation and dividing the second
by the first gives
\[
 \frac1{u_{r+1}}+2=2\left(\frac1{u_r}+2\right),\qquad
 \frac{d_{r+1}}{u_{r+1}}=\frac{d_r}{u_r}+1.
\]
Since $1/u_0+2=4$ and $d_0/u_0=2$, iteration yields
\begin{equation}\label{eq:iterate}
 u_r=\frac1{2^{r+2}-2},\qquad d_r=(r+2)u_r.
\end{equation}
For example, the first three choices give
\[
 \begin{array}{c|c|c|c}
 r &(u_r,v_r)& X^{1-d_r/2}T^{u_r}
   &\text{Condition for this term to be below }X\\ \hline
 1 &(1/6,2/3)&X^{3/4}T^{1/6}&T<X^{3/2}\\
 2 &(1/14,11/14)&X^{6/7}T^{1/14}&T<X^2\\
 3 &(1/30,13/15)&X^{11/12}T^{1/30}&T<X^{5/2}
 \end{array}
\]

\begin{proof}[Proof of Corollary~\ref{cor:poly}]
Choose the smallest integer $r\geq1$ with $r+2>2L$.
This choice is independent of $X$ and $\alpha$.
If $X^\delta\leq T\leq X^L$, then \eqref{eq:iterate} gives
\begin{align*}
 XT^{-1/2}&\leq X^{1-\delta/2},\\
 X^{1-d_r/2}T^{u_r}
 &\leq X^{1-d_r/2+Lu_r}
 =X^{1-(r+2-2L)/(2(2^{r+2}-2))}.
\end{align*}
Set
\[
 \eta=\frac12\min\left\{\frac16,\frac\delta2,\,
         \frac{r+2-2L}{2(2^{r+2}-2)}\right\}>0.
\]
All three contributions to $W(X,T)$ are then at most $X^{1-2\eta}$.
Applying Theorem~\ref{thm:pair} with $\varepsilon=\eta$ gives
\[
 |S_{k,\theta}(X,\alpha)|
 \ll_{k,\theta,\delta,L} X^\eta\cdot 3X^{1-2\eta}
 \ll_{k,\theta,\delta,L} X^{1-\eta}.
\]
\end{proof}

\clearpage
\bibliographystyle{amsplain}

\end{document}